\documentclass[11pt]{article}

\usepackage[T1]{fontenc}
\usepackage{amsmath,amssymb,amsthm,mathtools}
\usepackage{booktabs}
\usepackage{array}
\usepackage{enumitem}
\usepackage[a4paper,margin=28mm]{geometry}
\usepackage{microtype}
\usepackage[hidelinks]{hyperref}

\allowdisplaybreaks

\newcommand{\F}{\mathbb F}
\newcommand{\N}{\mathcal N}
\newcommand{\PP}{\mathcal P}
\newcommand{\QQ}{\mathcal Q}
\newcommand{\RR}{\mathcal R}
\newcommand{\BB}{\mathcal B}
\newcommand{\GL}{\operatorname{GL}}
\newcommand{\AGL}{\operatorname{AGL}}
\newcommand{\dir}{\operatorname{dir}}

\newcommand{\Gauss}[2]{%
  \genfrac{[}{]}{0pt}{}{#1}{#2}_{q}}
\newcommand{\Btype}{\mathsf B}
\newcommand{\Gtype}{\mathsf G}
\newcommand{\Ftype}{\mathsf F}

\newtheorem{theorem}{Theorem}
\newtheorem{lemma}[theorem]{Lemma}
\newtheorem{proposition}[theorem]{Proposition}
\newtheorem{corollary}[theorem]{Corollary}

\theoremstyle{definition}
\newtheorem{definition}[theorem]{Definition}

\theoremstyle{remark}
\newtheorem{remark}[theorem]{Remark}

\title{Extremal affine partitions of finite vector spaces:\\
a sharp dimension bound, classification,\\
and asymptotic enumeration}

\author{Yuriy Tarannikov\footnote{e-mail: yutarann@gmail.com}}
\date{}

\begin{document}

\maketitle

\begin{abstract}
Let $\PP=\{b_i+L_i\}_{i=1}^s$ be a partition of a finite-dimensional
vector space $V$ over $\F_q$ into nonempty affine subspaces, not
necessarily of equal dimensions. We prove the sharp inequality
$$
(q-1)\left(\dim V-\dim\bigcap_{i=1}^sL_i\right)\le s-1.
$$
This establishes the $q$-ary generalization of the binary bound
raised as a tempting conjecture by Filmus et al.

We characterize all partitions attaining equality. After factoring
out the common direction, every extremal partition is obtained by
independent-coordinate substitutions of elementary irreducible
partitions. For $q\ge3$, there is only one nontrivial irreducible
building block, namely the partition of $\F_q$ into its $q$ points.
For $q=2$, there is precisely one additional building block, the
partition of $\F_2^3$ into four affine lines of pairwise distinct
directions.

In particular, the maximum dimension $\N_q(m)$ admitting an
A-primitive partition into $q^m$ affine subspaces of codimension
$m$ is
$$
\N_q(m)=\frac{q^m-1}{q-1}.
$$
For $q\ge3$, the extremal homogeneous partition is unique up to
affine equivalence and is the fractal partition. In the binary
case, extremal partitions admit a canonical recursive description
by trees with two types of internal vertices.

We also determine the leading asymptotic term for the number
$c_q(n,m)$ of unordered partitions of $\F_q^n$ into affine
subspaces of fixed codimension $m$. For fixed $q$ and $m$,
$$
c_q(n,m)\sim C_q(m)q^{\N_q(m)n}
\qquad(n\to\infty),
$$
where the constant $C_q(m)$ is given by an explicit formula for
$q\ge3$ and by a recurrence for $q=2$. In particular,
$C_2(2)=7/12$ and $C_2(3)=61/9216$.
\end{abstract}



\section{Introduction}

\subsection{Affine partitions and the extremal problem}

Let $q$ be a prime power and let $V=\F_q^n$. An affine partition of
$V$ is a family
\[
\PP=\{E_1,\ldots,E_s\},
\qquad E_i=b_i+L_i,
\]
where each $L_i$ is a linear subspace of $V$ and
\[
V=\bigsqcup_{i=1}^s E_i.
\]

We regard partitions as unordered families of nonempty affine
subspaces.

Following the terminology of Agievich and
Tarannikov~\cite{Agievich2008,Tar2022}, a partition is called
\emph{A-primitive} if
\[
\bigcap_{i=1}^sL_i=\{0\}.
\]
In the literature on affine vector space partitions, this condition
is also called \emph{tightness}; see
\cite{Filmus2023,Bamberg2025}.

Of particular interest are homogeneous partitions, that is,
partitions whose parts have the same dimension. If all parts have
codimension $m$, then necessarily
\[
s=q^m.
\]

Tarannikov~\cite{Tar2022} introduced and investigated the extremal
function
\[
\N_q(m)=
\max\left\{
 n:\begin{array}{l}
 \text{there exists an A-primitive partition of $\F_q^n$}\\
 \text{into $q^m$ affine subspaces of codimension $m$}
 \end{array}
\right\}.
\]

Throughout the paper, put
\[
r_m=\frac{q^m-1}{q-1}
=1+q+\cdots+q^{m-1},
\qquad r_0=0.
\]

The recursive fractal construction gives
\[
\N_q(m)\ge r_m.
\]

Tarannikov~\cite{Tar2022} obtained the general bounds
\[
r_m\le\N_q(m)\le mq^{m-1}
\]
and proved separately that
\[
\N_q(2)=q+1.
\]

The principal questions are whether $\N_q(m)=r_m$ holds in
general and how to characterize the partitions attaining the
maximum dimension.

\subsection{Related results}

The study of affine partitions is closely connected with the study
of partitions into coordinate subcubes.

A coordinate subcube of $\{0,\ldots,q-1\}^n$ is obtained by fixing
some of the coordinates and leaving the others unrestricted.
When $q$ is a prime power, these are particular affine subspaces
of $\F_q^n$.

In the binary case, coordinate subcube partitions can be represented
by unsatisfiable CNF formulas: each subcube is the set of assignments
falsifying the corresponding clause. The disjointness of the
subcubes means that every assignment falsifies exactly one clause.
The recursive structure of the equality case in this setting is
closely related to the result of Aharoni and
Linial~\cite[Theorem~4]{AharoniLinial1986} on strongly minimal
unsatisfiable formulas of deficiency one.

Filmus et al.~\cite[Theorem~75]{Filmus2023} proved that every tight
minimal subcube cover of $\{0,\ldots,q-1\}^n$ has at least
\[
(q-1)n+1
\]
members. In particular, this bound applies to tight coordinate
subcube partitions. Together with the fractal construction, it
determines the maximum number of essential coordinates of a
partition into $q^m$ coordinate subcubes of codimension $m$.

Tarannikov~\cite{Tar2024} developed a structural approach to
coordinate subcube partitions, characterized non-expandable
partitions by the fractal construction, and established the
asymptotic formula
\[
c_q^{\mathrm{coord}}(n,m)\sim n^{r_m}
\]
for the number of partitions into coordinate subcubes of fixed
codimension $m$.

For arbitrary affine subspaces over $\F_2$, Filmus
et al.~\cite[Theorem~84]{Filmus2023} proved that every tight affine
vector space partition of dimension $n\ge1$ has at least $n+1$
parts. Thus, in our notation,
\[
\N_2(m)=2^m-1.
\]

The same authors raised as a tempting conjecture the common 
$q$-ary generalization of
these two bounds: every tight affine partition of $\F_q^n$ should
have at least $(q-1)n+1$ parts.

Affine vector space partitions, their constructions, and the
distinction between tightness and irreducibility were also studied
by Bamberg et al.~\cite{Bamberg2025}.

The present paper establishes the proposed general bound and
determines all its equality cases.

\subsection{Enumeration}

Let $c_q(n,m)$ denote the number of unordered partitions of
$\F_q^n$ into $q^m$ affine subspaces of dimension $n-m$, and let
$c_q^*(n,m)$ denote the number of such partitions that are
A-primitive.

The enumeration problem is related to the study of bent
rectangles; see Agievich~\cite{Agievich2008}. In particular, the
exact binary codimension-two formula is
\begin{equation}\label{eq:agievich}
c_2(n,2)
=
\frac13(2^n-1)(2^{n-1}-1)(7\cdot2^{n-1}-13).
\end{equation}
Consequently,
\[
c_2(n,2)\sim\frac7{12}2^{3n}.
\]

Tarannikov~\cite{Tar2022} obtained the decomposition
\begin{equation}\label{eq:tar-decomposition}
c_q(n,m)=
\sum_{h=m}^{\N_q(m)}
\Gauss{n}{h}c_q^*(h,m),
\end{equation}
where $\Gauss{n}{h}$ is the Gaussian binomial coefficient, with
the convention that it vanishes for $h>n$.

For fixed $q$ and $m$, the leading asymptotic term is therefore
determined by the A-primitive partitions of maximum dimension.

The classification established below enables us to determine this
leading term for every prime power $q$.

\subsection{Main results}

Our first result concerns arbitrary affine partitions, without the
assumption of equal dimensions.

\begin{theorem}[Essential-dimension bound]\label{th:main-bound}
Let $\PP=\{b_i+L_i\}_{i=1}^s$ be an affine partition of a
finite-dimensional vector space $V$ over $\F_q$. Then
\begin{equation}\label{eq:main-bound}
(q-1)\left(\dim V-\dim\bigcap_{i=1}^sL_i\right)\le s-1.
\end{equation}
\end{theorem}

A partition attaining equality in \eqref{eq:main-bound} will be
called \emph{extremal}.

The next result describes all extremal partitions. The notions of
independent-coordinate substitution and irreducibility are defined
in Section~\ref{sec:preliminaries}.

\begin{theorem}[Classification]\label{th:main-classification}
After factoring out its common direction, every extremal affine
partition over $\F_q$ is obtained by repeated independent-coordinate
substitutions of the following irreducible partitions:
\begin{enumerate}[label=\rm(\roman*)]
\item for every $q$, the partition of $\F_q$ into its $q$ points;
\item for $q=2$ only, the partition of $\F_2^3$ into four affine
lines of pairwise distinct directions.
\end{enumerate}
Conversely, every partition obtained by these substitutions is
extremal.

The decomposition into irreducible root partitions is canonical,
up to the corresponding affine equivalences.
\end{theorem}

In the homogeneous case, we obtain the following consequence.

\begin{theorem}[Maximum dimension and uniqueness]
\label{th:main-homogeneous}
For every prime power $q$ and every positive integer $m$,
\[
\boxed{\N_q(m)=r_m=\frac{q^m-1}{q-1}.}
\]
For $q\ge3$, every A-primitive partition of $\F_q^{r_m}$ into
$q^m$ affine subspaces of codimension $m$ is affinely equivalent
to the fractal partition.

For $q=2$, the corresponding extremal partitions are described by
rooted trees with two types of internal vertices, of weighted
depths one and two. In particular, for $m=3$ there are exactly
four affine-equivalence classes.
\end{theorem}

Finally, let
\begin{equation}\label{eq:A-definition}
A_q(m)=\sum_{j=0}^{m-1}jq^j
=\frac{(m-1)q^{m+1}-mq^m+q}{(q-1)^2},
\qquad A_q(0)=0.
\end{equation}

\begin{theorem}[Asymptotic enumeration]\label{th:main-enumeration}
For fixed $q$ and $m$, as $n\to\infty$,
\[
c_q(n,m)
=
C_q(m)q^{r_mn}
+
O\left(q^{(r_m-1)n}\right).
\]
For $q\ge3$,
\begin{equation}\label{eq:main-Cq}
\boxed{
C_q(m)=\frac{q^{-A_q(m)}}{(q-1)^{r_m}}.
}
\end{equation}
For $q=2$,
\begin{equation}\label{eq:main-C2}
\boxed{
C_2(m)=2^{-A_2(m)}D_m,
}
\end{equation}
where
\begin{equation}\label{eq:main-D}
D_0=D_1=1,\qquad
D_m=D_{m-1}^2+\frac43D_{m-2}^4
\quad(m\ge2).
\end{equation}
In particular,
\[
C_2(2)=\frac7{12},
\qquad
C_2(3)=\frac{61}{9216}.
\]
\end{theorem}

\section{Preliminaries and constructions}
\label{sec:preliminaries}

\subsection{Essential dimension and primitive quotients}

For an affine subspace $E=b+L$, write
\[
\dir(E)=L.
\]

For an affine partition
\[
\PP=\{E_i=b_i+L_i\}_{i=1}^s
\]
of $V$, put
\[
D(\PP)=\bigcap_{i=1}^sL_i.
\]

\begin{definition}
The \emph{essential dimension} of $\PP$ is
\[
d(\PP)=\dim V-\dim D(\PP).
\]
\end{definition}

Let $\pi:V\to V/D(\PP)$ be the quotient map. Every part of
$\PP$ is a union of cosets of $D(\PP)$. Hence
\[
\overline{\PP}=\{\pi(E_i):1\le i\le s\}
\]
is a partition of $V/D(\PP)$ into the same number of parts.

Moreover,
\[
\bigcap_i\dir(\pi(E_i))=\{0\}.
\]

We call $\overline{\PP}$ the \emph{primitive quotient} of $\PP$.
Its ambient dimension is $d(\PP)$, and passing to the primitive
quotient preserves the codimension of every part.

The same definitions apply to affine ambient spaces by identifying
their translation spaces with vector spaces.

Two partitions are called \emph{affinely equivalent} if an affine
isomorphism of their ambient spaces maps the parts of one partition
bijectively onto the parts of the other.

\subsection{Dual formulation}

Put
\[
M_i=L_i^\perp
=
\{\varphi\in V^*:\varphi|_{L_i}=0\}.
\]

Then
\begin{equation}\label{eq:dual-dimension}
d(\PP)=\dim\sum_{i=1}^sM_i.
\end{equation}
In particular,
\[
\PP\text{ is A-primitive}
\quad\Longleftrightarrow\quad
\sum_{i=1}^sM_i=V^*.
\]

Define the linear functional
\[
\lambda_i:M_i\to\F_q,
\qquad
\lambda_i(\varphi)=\varphi(b_i).
\]
It depends only on the affine subspace $E_i$, not on the choice of
its representative $b_i$.

We have
\[
E_i=
\{x\in V:\varphi(x)=\lambda_i(\varphi)
\text{ for every }\varphi\in M_i\}.
\]

\begin{lemma}\label{lem:dual-disjoint}
For two affine subspaces $E_i$ and $E_j$,
\[
E_i\cap E_j=\varnothing
\quad\Longleftrightarrow\quad
(\lambda_i-\lambda_j)|_{M_i\cap M_j}
\not\equiv0.
\]
In particular, disjoint affine subspaces satisfy
\[
M_i\cap M_j\ne\{0\}.
\]
\end{lemma}

\begin{proof}
The combined systems of affine equations are consistent if and only
if their prescribed linear functionals agree on $M_i\cap M_j$.

If they agree, they define a linear functional on $M_i+M_j$.
Extending this functional to $V^*$ gives evaluation at some point
of $V$, which belongs to both affine subspaces.
\end{proof}

Since $|E_i|=q^{\dim V-\dim M_i}$, the condition
\begin{equation}\label{eq:kraft}
\sum_{i=1}^s q^{-\dim M_i}=1
\end{equation}
together with pairwise disjointness is equivalent to completeness
of the partition. We refer to \eqref{eq:kraft} as the
\emph{Kraft equality}.

\subsection{Affine blocks and irreducibility}

\begin{definition}
Let $\PP$ be an affine partition. A nonempty subfamily
$\BB\subseteq\PP$ is an \emph{affine block} if
\[
B=\bigcup_{E\in\BB}E
\]
is an affine subspace.

We identify a block with its union when no ambiguity arises.

A block is \emph{nontrivial} if
\[
2\le|\BB|<|\PP|.
\]
A partition is \emph{irreducible} if it has no nontrivial affine
block.
\end{definition}

In particular, a partition of an affine line into its $q$ points
is irreducible, since the only affine subspaces of a line are
points and the whole line.

\subsection{Independent-coordinate substitution}

Let $\PP$ be an A-primitive partition of a vector space $V$,
let $E\in\PP$, and let $\QQ$ be an A-primitive partition of a
vector space $W$.

Define a partition of $V\oplus W$ by
\begin{equation}\label{eq:substitution}
\PP[E\leftarrow\QQ]
=
\{F\times W:F\in\PP,\ F\ne E\}
\cup
\{E\times G:G\in\QQ\}.
\end{equation}

We call this operation an \emph{independent-coordinate
substitution}.

\begin{proposition}\label{prop:substitution}
The partition \eqref{eq:substitution} is A-primitive. Its
ambient dimension and number of parts are respectively
\[
\dim V+\dim W,
\qquad
|\PP|+|\QQ|-1.
\]
If $\PP$ and $\QQ$ are extremal, then their substitution is
extremal.
\end{proposition}

\begin{proof}
The sets in \eqref{eq:substitution} are pairwise disjoint and
cover $V\oplus W$.

A vector belonging to every part direction has its $V$-component
in every direction of $\PP$ and its $W$-component in every
direction of $\QQ$. Both components therefore vanish.

The assertion concerning extremality follows from
\[
(|\PP|+|\QQ|-1)-1
=
(q-1)(\dim V+\dim W).
\]
\end{proof}

More generally, let
\[
\RR=\{A_1,\ldots,A_k\}
\]
be an A-primitive partition of $W$, and for each $i$ let
$\PP_i$ be an A-primitive partition of $V_i$.

The simultaneous substitution of the $\PP_i$ into the corresponding
parts of $\RR$ is the partition of
\[
W\oplus\bigoplus_{i=1}^kV_i
\]
whose parts are
\begin{equation}\label{eq:simultaneous}
A_i\times E\times\prod_{j\ne i}V_j,
\qquad E\in\PP_i.
\end{equation}
Here the factor $E$ occupies the $i$-th child coordinate space.

The partition $\RR$ is called the \emph{root partition} of this
representation.

\subsection{The generalized fractal construction}

Let $T$ be a finite rooted tree in which each internal vertex has
exactly $q$ children.

Assign an independent coordinate functional $x_v$ to every
internal vertex $v$. Label its outgoing edges by the elements of
$\F_q$, each occurring exactly once.

For each leaf $w$, define an affine subspace by the equations
\[
x_v=c_v
\]
along the path from the root to $w$, where $c_v$ is the label of
the edge followed at $v$. All coordinates not belonging to the
path are unrestricted.

This is the \emph{generalized fractal partition} associated with
$T$.

If $T$ has $n$ internal vertices, then it has
\[
1+(q-1)n
\]
leaves. The resulting partition of $\F_q^n$ is A-primitive,
because every coordinate is fixed by at least one part.

The codimension of a part is the depth of its leaf.

The construction is equivalently obtained by successive
independent-coordinate substitutions of partitions of $\F_q$
into its $q$ points.

In particular, for the complete $q$-ary tree of depth $m$, the
associated partition has $q^m$ parts of codimension $m$ and
ambient dimension
\[
1+q+\cdots+q^{m-1}=r_m.
\]

We call this the \emph{fractal partition of codimension $m$}.

\begin{proposition}[Fractal lower bound]\label{prop:lower}
For every prime power $q$ and every positive integer $m$,
\[
\N_q(m)\ge r_m.
\]
\end{proposition}

\begin{proof}
The complete $q$-ary tree construction described above gives the
required A-primitive partition.
\end{proof}

Equivalently, the construction can be written recursively as
\[
V=\F_q\oplus\bigoplus_{c\in\F_q}W_c,
\qquad \dim W_c=r_{m-1}.
\]
In the layer with first coordinate $c$, use a copy of the
codimension-$(m-1)$ fractal partition in $W_c$, leaving every
other $W_b$, $b\ne c$, unrestricted.

The resulting parts have dimension
\[
r_{m-1}-(m-1)+(q-1)r_{m-1}
=r_m-m.
\]

\subsection{The exceptional binary partition}

Over $\F_2$, consider the following partition of $\F_2^3$ into
four affine lines:
\begin{equation}\label{eq:G}
\begin{aligned}
G_1&=\{000,001\},\\
G_2&=\{100,110\},\\
G_3&=\{011,111\},\\
G_4&=\{010,101\}.
\end{aligned}
\end{equation}

Its four directions are
\[
\langle e_3\rangle,\quad
\langle e_2\rangle,\quad
\langle e_1\rangle,\quad
\langle e_1+e_2+e_3\rangle.
\]

They are pairwise distinct. The partition is therefore
A-primitive.

It is also irreducible: a nontrivial proper affine block would
have to consist of two lines forming an affine plane, and such
lines would have to be parallel.

Since $4=1+3$, the partition is extremal.

We denote its affine-equivalence type by $\Gtype$. The type of
the partition of $\F_2$ into two points is denoted by $\Btype$.

The ordinary fractal partition of codimension two, denoted by
$\Ftype$, has two pairs of parallel lines. Thus $\Ftype$ and
$\Gtype$ are not affinely equivalent.

\section{The sharp essential-dimension bound}
\label{sec:bound}

The proof of Theorem~\ref{th:main-bound} uses affine partitions
with possibly unequal dimensions. This stronger formulation makes
it possible to apply induction both to hyperplane sections and to
partitions of smaller affine fibres.

\subsection{An invariant-union lemma}

\begin{lemma}[Invariant unions]\label{lem:invariant}
Let
\[
B=\bigsqcup_{j=1}^p E_j,
\qquad E_j=b_j+L_j,
\]
be a nonempty disjoint union of affine subspaces of a vector
space $V$ over $\F_q$.

Suppose that $B$ is invariant under translations by a linear
subspace $R$, that is,
\[
B+R=B.
\]

Put
\[
D=R\cap\bigcap_{j=1}^pL_j.
\]

Then
\begin{equation}\label{eq:invariant}
(q-1)(\dim R-\dim D)\le p-1.
\end{equation}

If equality holds, then $B$ is an affine subspace. Moreover, if
$p>1$, then no $L_j$ contains $R$, and every coset of $R$ contained
in $B$ meets every one of the $p$ parts.
\end{lemma}

Theorem~\ref{th:main-bound} and Lemma~\ref{lem:invariant} will be
proved simultaneously by strong induction on the number of parts.

More precisely, let $\mathsf A_s$ denote the assertion of
Theorem~\ref{th:main-bound} for partitions with at most $s$ parts,
and let $\mathsf I_s$ denote Lemma~\ref{lem:invariant} for unions
of at most $s$ parts.

We prove successively
\[
\mathsf A_1,\quad\mathsf I_1,\quad
\mathsf A_2,\quad\mathsf I_2,\quad\ldots,
\]
using the implications
\[
\mathsf A_{s-1},\mathsf I_{s-1}
\Longrightarrow\mathsf A_s,
\qquad
\mathsf A_s\Longrightarrow\mathsf I_s.
\]

We first establish the second implication.

\begin{proof}[Proof of $\mathsf A_s\Longrightarrow\mathsf I_s$]
Assume that Theorem~\ref{th:main-bound} holds for every affine
partition with at most $s$ parts, and let $p\le s$.

If $R=D$, inequality \eqref{eq:invariant} is immediate. Equality
in this case is possible only for $p=1$, when $B$ is already an
affine subspace.

Suppose now that $R\ne D$.

We construct a descending sequence of subspaces
\[
R=R_0\supsetneq R_1\supsetneq\cdots
\supsetneq R_k=D
\]
and pairwise disjoint nonempty index sets
\[
J_1,\ldots,J_k\subseteq\{1,\ldots,p\}.
\]

Suppose $R_{\ell-1}\ne D$. Choose an index $j_\ell$ such that
\[
R_{\ell-1}\nsubseteq L_{j_\ell},
\]
and choose $x_\ell\in E_{j_\ell}$.

Since $R_{\ell-1}\subseteq R$ and $B$ is $R$-invariant,
\[
x_\ell+R_{\ell-1}\subseteq B.
\]

The nonempty intersections of the $E_j$ with the affine space
$x_\ell+R_{\ell-1}$ form an affine partition of that space.

Put
\[
J_\ell=
\{j:E_j\cap(x_\ell+R_{\ell-1})\ne\varnothing\}
\]
and
\[
R_\ell=
R_{\ell-1}\cap\bigcap_{j\in J_\ell}L_j.
\]

The choice of $j_\ell$ implies
\[
R_\ell\subsetneq R_{\ell-1}.
\]

The common direction of the fibre partition is $R_\ell$.
Since the partition has $|J_\ell|\le p\le s$ parts,
the assertion $\mathsf A_s$ gives
\begin{equation}\label{eq:fibre-bound}
(q-1)(\dim R_{\ell-1}-\dim R_\ell)
\le |J_\ell|-1.
\end{equation}

We claim that the index sets $J_\ell$ are pairwise disjoint.

Indeed, if $j\in J_h$ for some $h<\ell$, then
\[
R_{\ell-1}\subseteq R_h\subseteq L_j.
\]
Consequently, if $E_j$ met the new fibre
$x_\ell+R_{\ell-1}$, it would contain the entire fibre.
In particular, it would contain $x_\ell$.

Since $x_\ell\in E_{j_\ell}$ and the original parts are disjoint,
this would imply $j=j_\ell$, contrary to
$R_{\ell-1}\nsubseteq L_{j_\ell}$.

Thus
\[
J_\ell\cap\bigcup_{h<\ell}J_h=\varnothing.
\]

The construction terminates because the dimension decreases
strictly at each step and $D\subseteq R_\ell$ throughout.
It can terminate only when $R_k=D$.

Summing \eqref{eq:fibre-bound}, we obtain
\begin{align*}
(q-1)(\dim R-\dim D)
&\le\sum_{\ell=1}^k(|J_\ell|-1)\\
&\le p-k\\
&\le p-1.
\end{align*}
This proves \eqref{eq:invariant}.

We now examine equality. Put
\[
u=p-\sum_{\ell=1}^k|J_\ell|
\]
and
\[
\delta_\ell=
|J_\ell|-1-
(q-1)(\dim R_{\ell-1}-\dim R_\ell).
\]
All these quantities are nonnegative. We have the exact identity
\begin{equation}\label{eq:fibre-deficit}
p-1-(q-1)(\dim R-\dim D)
=
u+(k-1)+\sum_{\ell=1}^k\delta_\ell.
\end{equation}

Suppose that equality holds in \eqref{eq:invariant} and $p>1$.
Then $R\ne D$, and \eqref{eq:fibre-deficit} implies
\[
u=0,\qquad k=1,\qquad\delta_1=0.
\]
In particular,
\[
|J_1|=p.
\]

Thus every permissible first nontrivial fibre meets all $p$ parts.

No $L_j$ can contain $R$. Otherwise a nontrivial first fibre,
which must meet $E_j$, would be entirely contained in $E_j$ and
could not meet any other part.

It follows that the first fibre may be chosen through any point
of $B$: if $x\in E_j$, then $R\nsubseteq L_j$, so $x+R$ is a
permissible nontrivial first fibre.

Consequently, every coset of $R$ contained in $B$ meets all the
parts $E_j$.

Let $\pi:V\to V/R$ be the quotient map. For every $j$ we obtain
\[
\pi(E_j)=\pi(B).
\]
Since $\pi(E_j)$ is affine, so is $\pi(B)$. Finally, the
$R$-invariance of $B$ gives
\[
B=\pi^{-1}(\pi(B)),
\]
which is an affine subspace.

This also proves the equality assertion of the lemma.
\end{proof}

The use of successively smaller fibre directions is essential:
after a part has occurred in one extracted fibre, its direction
contains all subsequent fibre directions. Therefore it cannot
occur again in a nontrivial extraction.

\subsection{Hyperplane sections}

Let $\PP=\{E_i=b_i+L_i\}_{i=1}^s$ be an affine partition of
$V=\F_q^n$.

Choose a nonzero functional $\varphi\in V^*$ belonging to at
least one $M_i=L_i^\perp$.

For $c\in\F_q$, put
\[
K=\ker\varphi,\qquad
H_c=\{x\in V:\varphi(x)=c\}.
\]

Let
\[
T=\{i:\varphi|_{L_i}\ne0\},
\qquad
I_c=\{i:E_i\subseteq H_c\},
\]
and write
\[
t=|T|,\qquad p_c=|I_c|.
\]

Then
\begin{equation}\label{eq:layer-total}
s=t+\sum_{c\in\F_q}p_c.
\end{equation}

Every transverse part $E_i$, $i\in T$, meets every layer and
satisfies
\[
|E_i\cap H_c|=\frac{|E_i|}{q},
\qquad
\dir(E_i\cap H_c)=L_i\cap K.
\]

Counting points in $H_c$, we obtain
\begin{equation}\label{eq:layer-count}
q^{n-1}
=
\sum_{i\in I_c}|E_i|
+
\frac1q\sum_{i\in T}|E_i|.
\end{equation}

Thus the total cardinality of the parts contained in $H_c$ is
independent of $c$.

The choice of $\varphi$ ensures that this cardinality is positive
for at least one layer. Consequently,
\begin{equation}\label{eq:positive-layers}
p_c\ge1\qquad(c\in\F_q).
\end{equation}

The numbers $p_c$ need not be equal when the original parts have
different dimensions.

\subsection{Proof of the essential-dimension bound}

\begin{proof}[Proof of Theorem~\ref{th:main-bound}]
For a single part, the partition consists of the entire ambient
space and has essential dimension zero. This proves $\mathsf A_1$;
the corresponding invariant-union assertion $\mathsf I_1$ is
immediate.

Suppose $s>1$ and assume $\mathsf A_{s-1}$ and
$\mathsf I_{s-1}$.

Passing to the primitive quotient, we may assume that
\[
\bigcap_iL_i=\{0\},
\qquad \dim V=n.
\]

It suffices to prove
\[
(q-1)n\le s-1.
\]

Since $s>1$, every part is proper. Choose a nonzero functional
$\varphi\in M_1$, and use the notation of the preceding subsection.

Fix $a\in\F_q$. The nonempty sections of the original partition
in $H_a$ form an affine partition $\PP_a$ with $t+p_a$ parts.

By \eqref{eq:positive-layers},
\[
t+p_a\le s-(q-1)<s.
\]

Let
\[
R=K\cap\bigcap_{i\in T\cup I_a}L_i,
\qquad r=\dim R.
\]
This is the common direction of $\PP_a$.

The assertion $\mathsf A_{s-1}$ applied to the section partition
gives
\begin{equation}\label{eq:section-bound}
(q-1)(n-1-r)\le t+p_a-1.
\end{equation}

For $c\ne a$, put
\[
B_c=\bigsqcup_{i\in I_c}E_i,
\qquad
D_c=R\cap\bigcap_{i\in I_c}L_i,
\qquad d_c=\dim D_c.
\]

We claim that $B_c$ is invariant under translations by $R$.

Indeed, each transverse section $E_i\cap H_c$, $i\in T$, is
$R$-invariant, because
\[
R\subseteq L_i\cap K.
\]
Its union with the other transverse sections is therefore
$R$-invariant. The layer $H_c$ is also $R$-invariant, and
\[
B_c=H_c\setminus\bigcup_{i\in T}(E_i\cap H_c).
\]
This proves the claim.

Since $p_c<s$, the assertion $\mathsf I_{s-1}$ gives
\begin{equation}\label{eq:discarded-bound}
(q-1)(r-d_c)\le p_c-1
\qquad(c\ne a).
\end{equation}

By primitivity,
\[
\bigcap_{c\ne a}D_c
=
R\cap\bigcap_{i\notin T\cup I_a}L_i
=\{0\}.
\]

Subadditivity of codimension inside $R$ yields
\[
r\le\sum_{c\ne a}(r-d_c).
\]
Hence
\begin{equation}\label{eq:R-bound}
(q-1)r\le\sum_{c\ne a}(p_c-1).
\end{equation}

Combining \eqref{eq:section-bound} and \eqref{eq:R-bound},
we obtain
\begin{align*}
(q-1)n
&=(q-1)(n-1-r)+(q-1)r+(q-1)\\
&\le t+p_a-1+\sum_{c\ne a}(p_c-1)+(q-1)\\
&=t+\sum_cp_c-1\\
&=s-1.
\end{align*}

This proves $\mathsf A_s$. The implication
$\mathsf A_s\Longrightarrow\mathsf I_s$, proved above, completes
the simultaneous induction.
\end{proof}

\subsection{The dual bound}

The following formulation is an immediate consequence of
Theorem~\ref{th:main-bound}.

\begin{corollary}[Dual essential-dimension bound]
\label{cor:dual-bound}
Let $M_1,\ldots,M_s$ be linear subspaces of a finite-dimensional
vector space $W$ over $\F_q$, and let
\[
\lambda_i:M_i\to\F_q
\]
be linear functionals.

Suppose that
\[
(\lambda_i-\lambda_j)|_{M_i\cap M_j}\not\equiv0
\qquad(i\ne j)
\]
and that the Kraft equality
\[
\sum_{i=1}^s q^{-\dim M_i}=1
\]
holds.

Then
\[
\boxed{
(q-1)\dim\sum_{i=1}^sM_i\le s-1.
}
\]
\end{corollary}

\begin{proof}
For each $i$, define
\[
E_i=\{x\in W^*:x|_{M_i}=\lambda_i\}.
\]

The offset-incompatibility condition and
Lemma~\ref{lem:dual-disjoint} imply that these affine subspaces
are pairwise disjoint.

The Kraft equality implies
\[
\sum_i|E_i|
=
q^{\dim W}\sum_i q^{-\dim M_i}
=
|W^*|.
\]
Thus the $E_i$ form a partition of $W^*$.

Its essential dimension is $\dim\sum_iM_i$.
The assertion follows from Theorem~\ref{th:main-bound}.
\end{proof}

\begin{remark}
The completeness condition in
Corollary~\ref{cor:dual-bound} is essential. Pairwise
offset incompatibility alone describes a disjoint family, not
necessarily a partition, and does not imply the stated bound.
\end{remark}

\subsection{The extremal dimension for homogeneous partitions}

\begin{corollary}\label{cor:exact-dimension}
For every prime power $q$ and every positive integer $m$,
\[
\N_q(m)=\frac{q^m-1}{q-1}.
\]
\end{corollary}

\begin{proof}
An A-primitive partition of $\F_q^n$ into affine subspaces of
codimension $m$ has $q^m$ parts.
Theorem~\ref{th:main-bound} gives
\[
(q-1)n\le q^m-1,
\]
and the reverse bound is Proposition~\ref{prop:lower}.
\end{proof}

\section{Structure of equality cases}
\label{sec:equality}

\subsection{A deficit identity}

We retain the notation of the proof of
Theorem~\ref{th:main-bound}.

For an A-primitive partition $\PP$ define its deficit by
\[
\Delta(\PP)=s-1-(q-1)n.
\]

For the section partition $\PP_a$, put
\[
\Delta_a=t+p_a-1-(q-1)(n-1-r).
\]

For each $c\ne a$ define
\[
\varepsilon_c=p_c-1-(q-1)(r-d_c),
\]
and put
\[
\eta=\sum_{c\ne a}(r-d_c)-r.
\]

All of these quantities are nonnegative. Direct substitution
gives the identity
\begin{equation}\label{eq:global-deficit}
\boxed{
\Delta(\PP)
=
\Delta_a+
\sum_{c\ne a}\varepsilon_c+
(q-1)\eta.
}
\end{equation}

Consequently, if $\PP$ is extremal, then
\begin{equation}\label{eq:all-equalities}
\Delta_a=0,\qquad
\varepsilon_c=0\quad(c\ne a),\qquad
\eta=0.
\end{equation}

In particular, the primitive quotient of every section partition
arising in the proof is itself extremal, and
\begin{equation}\label{eq:discarded-equality}
(q-1)(r-d_c)=p_c-1
\qquad(c\ne a).
\end{equation}

The identities \eqref{eq:fibre-deficit} and
\eqref{eq:global-deficit} distinguish the two levels of the
equality argument: global extremality forces equality in every
discarded layer, and equality within a discarded layer forces the
successive fibre extraction to use a single fibre meeting all
parts.

\subsection{Affineness of layer unions}

\begin{lemma}\label{lem:layer-affine}
Let $\PP=\{b_i+L_i\}_{i=1}^s$ be an extremal affine partition,
possibly with unequal-dimensional parts. Let
\[
0\ne\varphi\in\bigcup_iL_i^\perp.
\]
For each $c\in\F_q$, the union
\[
B_c=
\bigcup_{\{i:E_i\subseteq H_c\}}E_i,
\qquad
H_c=\{x:\varphi(x)=c\},
\]
is a nonempty affine subspace.
\end{lemma}

\begin{proof}
Let $D_0=\bigcap_iL_i$. Since $\varphi$ annihilates at least one
$L_i$, we have $D_0\subseteq\ker\varphi$. Thus $\varphi$ descends
to the primitive quotient.

Affine subspaces lift to affine subspaces under the quotient map,
so it suffices to consider the primitive case.

Use the notation of Section~\ref{sec:bound}.
Equation~\eqref{eq:layer-count} implies that the total cardinality
of the contained parts is positive and independent of the layer.
Thus $p_c\ge1$ for every $c$.

Fix $c$, choose $a\ne c$, and let $R$ be the common direction of
the section partition in $H_a$.

As in the proof of Theorem~\ref{th:main-bound}, each transverse
section in $H_c$ is $R$-invariant. Its complement $B_c$ in $H_c$
is therefore $R$-invariant.

Put
\[
D_c=R\cap\bigcap_{i\in I_c}L_i.
\]

By \eqref{eq:global-deficit} and extremality, the corresponding
invariant-union inequality is an equality:
\[
(q-1)(\dim R-\dim D_c)=p_c-1.
\]

If $p_c=1$, then $B_c$ is a single affine part.

Suppose $p_c>1$. By the equality assertion of
Lemma~\ref{lem:invariant}, no direction $L_i$, $i\in I_c$,
contains $R$, and every coset of $R$ contained in $B_c$
meets all its parts.

For the quotient map $\pi:V\to V/R$, this implies
\[
\pi(E_i)=\pi(B_c)
\qquad(i\in I_c).
\]
The set $\pi(B_c)$ is therefore affine. Since $B_c$ is
$R$-invariant,
\[
B_c=\pi^{-1}(\pi(B_c))
\]
is affine as well.
\end{proof}

\begin{corollary}[Incidence spectrum in the homogeneous case]
\label{cor:spectrum}
Let $\PP$ be an extremal homogeneous partition of codimension $m$.
For $0\ne\varphi\in V^*$, let
\[
\mu(\varphi)=|\{i:\varphi\in M_i\}|.
\]
Then
\[
\mu(\varphi)\in\{0,q,q^2,\ldots,q^m\}.
\]
\end{corollary}

\begin{proof}
If $\mu(\varphi)>0$, the number $p$ of parts contained in a given
layer of $\varphi$ is independent of the layer, since all parts
have equal cardinality.

By Lemma~\ref{lem:layer-affine}, their union is affine.
Its cardinality is
\[
p q^{n-m},
\]
which must be a power of $q$. Thus $p=q^j$ for some
$0\le j\le m-1$.

Since $\mu(\varphi)=qp$, the result follows.
\end{proof}

\subsection{Decomposition of an affine block}

\begin{lemma}[Independent-coordinate block decomposition]
\label{lem:block}
Let $\PP=\{E_i=b_i+L_i\}_{i=1}^s$ be an A-primitive extremal
partition of $V=\F_q^n$.

Suppose that
\[
B=\bigsqcup_{j\in J}E_j=b+U
\]
is a nontrivial affine block with $p=|J|$ parts.

Let $\QQ$ be the partition obtained by replacing these $p$ parts
by the single part $B$.

Then the primitive quotients of $\QQ$ and of the internal
partition of $B$ are both extremal, and their essential dimensions
sum to $n$.

Moreover, $\PP$ is affinely equivalent to an independent-coordinate
substitution of the internal primitive quotient into the
corresponding part of the primitive quotient of $\QQ$.
\end{lemma}

\begin{proof}
Put
\[
D=\bigcap_{j\in J}L_j,
\qquad
R=U\cap\bigcap_{i\notin J}L_i.
\]

As $E_j\subseteq B$ for $j\in J$, we have $D\subseteq U$.
The common direction of the coarser partition $\QQ$ is $R$.

Write
\[
r=\dim R,\qquad d=\dim U-\dim D.
\]

By primitivity of $\PP$,
\[
R\cap D=\{0\}.
\]
Since $R,D\subseteq U$, it follows that
\begin{equation}\label{eq:block-rd}
r\le d.
\end{equation}

The coarser partition has $s-p+1$ parts and essential dimension
$n-r$. Theorem~\ref{th:main-bound} gives
\begin{equation}\label{eq:block-outer}
(q-1)(n-r)\le s-p.
\end{equation}

The internal partition of $B$ has $p$ parts and essential
dimension $d$. Its primitive quotient is naturally a partition
of an affine space with translation space $U/D$.
Theorem~\ref{th:main-bound} gives
\begin{equation}\label{eq:block-inner}
(q-1)d\le p-1.
\end{equation}

Adding \eqref{eq:block-outer} and \eqref{eq:block-inner}, and using
$s-1=(q-1)n$, yields
\[
(q-1)(n-r+d)\le(q-1)n.
\]
Therefore $d\le r$.

Together with \eqref{eq:block-rd}, this proves
\[
d=r,
\qquad
U=D\oplus R.
\]

Both inequalities \eqref{eq:block-outer} and
\eqref{eq:block-inner} are equalities. Thus the two primitive
quotients are extremal and have dimensions $n-r$ and $r$.

It remains to prove the asserted reconstruction.

After a translation, suppose $B=U$.
Choose a complement $W$ of $R$ in $V$ that contains $D$.
Then
\[
V=W\oplus R,
\qquad B=D\oplus R.
\]

Every part outside $B$ has direction containing $R$, and hence is
of the form
\[
F_i\times R
\]
for an affine subspace $F_i$ of $W$.

Every part inside $B$ has direction containing $D$, and hence is
of the form
\[
D\times G_j
\]
for an affine subspace $G_j$ of $R$.

The $G_j$ partition $R$ and form the internal primitive quotient
under the identification $U/D\cong R$.

Thus
\[
\PP=
\{F_i\times R:i\notin J\}
\cup
\{D\times G_j:j\in J\},
\]
which is the required independent-coordinate substitution.
\end{proof}

\begin{corollary}\label{cor:block-size}
Every affine block with $p$ parts in an extremal partition
satisfies
\[
p\equiv1\pmod{q-1}.
\]
\end{corollary}

\begin{proof}
For a nontrivial block, Lemma~\ref{lem:block} gives
$p-1=(q-1)r$. The assertion is immediate for singleton blocks
and for the entire partition.
\end{proof}

\subsection{Irreducible extremal partitions}

\begin{lemma}[Minimal incidence]\label{lem:minimal-incidence}
Let $\PP$ be an irreducible extremal partition.
For every
\[
0\ne\varphi\in\bigcup_iM_i,
\]
each layer of $\varphi$ contains exactly one whole part of
$\PP$. Equivalently,
\begin{equation}\label{eq:minimal-incidence}
|\{i:\varphi\in M_i\}|=q.
\end{equation}
\end{lemma}

\begin{proof}
By Lemma~\ref{lem:layer-affine}, the union of the parts contained
in any one layer is a nonempty affine block.

This block is proper, since it is contained in a proper affine
hyperplane. Irreducibility implies that it consists of a single
part.
\end{proof}

\begin{lemma}[Homogeneity]\label{lem:homogeneity}
Every nontrivial irreducible extremal affine partition consists of
parts of the same dimension.
\end{lemma}

\begin{proof}
Let $E_i$ and $E_j$ be two distinct parts.
By Lemma~\ref{lem:dual-disjoint}, there exists
\[
0\ne\varphi\in M_i\cap M_j
\]
such that
\[
\varphi(b_i)\ne\varphi(b_j).
\]

Thus $E_i$ and $E_j$ are contained in two distinct layers of
$\varphi$.

By Lemma~\ref{lem:minimal-incidence}, each of these layers contains
exactly one whole part. Equation~\eqref{eq:layer-count} shows that
the cardinalities of these two parts are equal.

Hence $\dim E_i=\dim E_j$. Since the choice of $i,j$ was arbitrary,
all parts have equal dimension.
\end{proof}

Therefore, for a nontrivial A-primitive irreducible extremal
partition, there exists a positive integer $m$ such that
\begin{equation}\label{eq:irr-parameters}
s=q^m,\qquad n=r_m,\qquad \dim M_i=m.
\end{equation}

\begin{lemma}[Pairwise dual intersections]\label{lem:pair}
Under the assumptions of \eqref{eq:irr-parameters},
\[
\dim(M_i\cap M_j)=1
\qquad(i\ne j).
\]
\end{lemma}

\begin{proof}
Fix $i$. By Lemma~\ref{lem:dual-disjoint}, every $M_j$, $j\ne i$,
meets $M_i$ nontrivially.

Count pairs $(P,j)$ in which $P$ is a one-dimensional subspace of
$M_i$, $j\ne i$, and $P\subseteq M_j$.

The space $M_i$ has $r_m$ one-dimensional subspaces. By
Lemma~\ref{lem:minimal-incidence}, each is contained in exactly
$q-1$ other $M_j$.

Thus the total number of pairs is
\[
(q-1)r_m=q^m-1=s-1.
\]

There are $s-1$ possible indices $j\ne i$, and each occurs in at
least one pair. Consequently, each occurs in exactly one pair.

This means that $M_i\cap M_j$ contains exactly one
one-dimensional subspace, proving the assertion.
\end{proof}

\begin{remark}
For each occupied projective point $P$, the set of indices
\[
\mathcal I_P=\{i:P\subseteq M_i\}
\]
has cardinality $q$. By Lemma~\ref{lem:pair}, every pair of
distinct indices belongs to precisely one such set.

Thus the occupied projective points give a Steiner system
$S(2,q,q^m)$ on the set of parts. The additional linear structure
of the $M_i$ will be decisive in the following section.
\end{remark}

\section{Classification of irreducible extremal partitions}
\label{sec:irreducible}

\subsection{A rank inequality}

The incidence properties established above imply a sharp rank
bound for every ordering of the dual subspaces.

\begin{lemma}[Rank inequality]\label{lem:rank}
Let $M_1,\ldots,M_{q^m}$ be $m$-dimensional subspaces of a vector
space over $\F_q$. Assume that
\begin{enumerate}[label=\rm(\roman*)]
\item $M_i\cap M_j\ne\{0\}$ for all distinct $i,j$;
\item every one-dimensional subspace contained in at least one
$M_i$ is contained in exactly $q$ of them.
\end{enumerate}

For any ordering of the $M_i$, put
\[
S_0=\{0\},\qquad
S_k=M_1+\cdots+M_k,
\qquad
\delta_k=\dim S_k-\dim S_{k-1}.
\]

Then
\begin{equation}\label{eq:rank-increment}
\delta_k\le m-\lceil\log_q k\rceil,
\qquad 1\le k\le q^m.
\end{equation}

Consequently,
\begin{equation}\label{eq:rank-sum}
\dim\sum_{i=1}^{q^m}M_i\le r_m.
\end{equation}

If equality holds in \eqref{eq:rank-sum}, then equality holds in
\eqref{eq:rank-increment} for every $k$ and every ordering.
\end{lemma}

\begin{proof}
Put
\[
d_k=\dim(M_k\cap S_{k-1}).
\]

For every $j<k$, choose a one-dimensional subspace
\[
P_j\subseteq M_k\cap M_j.
\]

Every chosen $P_j$ belongs to $M_k$, and by assumption it occurs
in at most $q-1$ other subspaces. Therefore the $k-1$ selected
indices give at least
\[
\frac{k-1}{q-1}
\]
distinct one-dimensional subspaces of $M_k\cap S_{k-1}$.

It follows that
\[
\frac{q^{d_k}-1}{q-1}
\ge\frac{k-1}{q-1}.
\]

Thus
\[
q^{d_k}\ge k,
\qquad
d_k\ge\lceil\log_q k\rceil.
\]

Since $\delta_k=m-d_k$, this proves
\eqref{eq:rank-increment}.

Summing over $k$, we obtain
\begin{align*}
\dim\sum_{i=1}^{q^m}M_i
&\le\sum_{k=1}^{q^m}
\bigl(m-\lceil\log_q k\rceil\bigr)\\
&=\sum_{j=0}^{m-1}q^j\\
&=r_m.
\end{align*}

For the middle equality, count the pairs $(k,j)$ satisfying
\[
0\le j\le m-1,\qquad 1\le k\le q^j.
\]

If the sum has dimension $r_m$, then no individual bound on
$\delta_k$ can be strict. Since the original ordering was
arbitrary, equality holds for every ordering.
\end{proof}

\subsection{Exclusion of higher codimensions}

\begin{theorem}\label{th:irreducible-restriction}
Let $\PP$ be a nontrivial A-primitive irreducible extremal
partition over $\F_q$. Then:
\begin{enumerate}[label=\rm(\roman*)]
\item if $q\ge3$, the common codimension is $m=1$;
\item if $q=2$, the common codimension satisfies $m\le2$.
\end{enumerate}
\end{theorem}

\begin{proof}
By Lemma~\ref{lem:homogeneity}, the partition is homogeneous.
Its parameters satisfy \eqref{eq:irr-parameters}.

The dual subspaces satisfy the assumptions of
Lemma~\ref{lem:rank}, and primitivity gives
\[
\dim\sum_iM_i=r_m.
\]

Hence every increment in the rank inequality must attain its upper
bound, for every ordering.

\medskip
\noindent
\emph{Case 1: $q\ge3$.}

Suppose $m\ge2$.

Choose one of the dual spaces and label it $M_3$.
Choose two linearly independent vectors $u,v\in M_3$.

By minimal incidence, there are other spaces containing
$\langle u\rangle$ and $\langle v\rangle$, respectively.
By Lemma~\ref{lem:pair}, these other spaces must be distinct,
since a space different from $M_3$ cannot contain both independent
vectors.

Label two such spaces $M_1$ and $M_2$.

Then
\[
\dim\bigl(M_3\cap(M_1+M_2)\bigr)\ge2.
\]
Consequently,
\[
\delta_3\le m-2.
\]

On the other hand, since $q\ge3$,
\[
\lceil\log_q3\rceil=1.
\]
Equality in \eqref{eq:rank-increment} requires
\[
\delta_3=m-1,
\]
a contradiction.

Thus $m=1$.

\medskip
\noindent
\emph{Case 2: $q=2$.}

Suppose $m\ge3$.

Choose a dual space $M_4$ and three linearly independent vectors
$u,v,w\in M_4$.

Each of the corresponding one-dimensional subspaces is contained
in exactly one other dual space. These three other spaces are
distinct by Lemma~\ref{lem:pair}. Label them $M_1,M_2,M_3$.

Then
\[
\dim\bigl(M_4\cap(M_1+M_2+M_3)\bigr)\ge3,
\]
and consequently
\[
\delta_4\le m-3.
\]

But equality in the rank inequality requires
\[
\delta_4=m-\lceil\log_24\rceil=m-2,
\]
again a contradiction.

Thus $m\le2$.
\end{proof}

\begin{remark}\label{rem:binary-distinction}
The distinction between $q=2$ and $q\ge3$ is visible directly in
the rank increments.

For $q\ge3$, two independent intersections among the first three
spaces force a strict inequality because
$\lceil\log_q3\rceil=1$.

For $q=2$, one has $\lceil\log_23\rceil=2$, so the same argument
does not exclude codimension two. Three independent intersections
among the first four spaces are needed, and these are available
only in codimension at least three.
\end{remark}

\subsection{The remaining binary codimension-two case}

\begin{lemma}\label{lem:G-unique}
Every A-primitive irreducible extremal partition of codimension
two over $\F_2$ is affinely equivalent to the partition
$\Gtype$ in \eqref{eq:G}.
\end{lemma}

\begin{proof}
Such a partition consists of four affine lines in $\F_2^3$.

Two parallel lines would form an affine plane and hence a
nontrivial affine block. Thus all four directions are distinct.

Conversely, a partition into four affine lines of distinct
directions is irreducible, since any nontrivial proper affine
block would have to consist of two parallel lines.

Represent the directions by nonzero vectors
\[
d_1,d_2,d_3,d_4\in\F_2^3.
\]

The sum of all points of $\F_2^3$ is zero. Since the two points
of an affine line of direction $d_i$ have sum $d_i$, we obtain
\[
d_1+d_2+d_3+d_4=0.
\]

The vectors are distinct and nonzero. Any three are independent:
a dependence among three distinct nonzero binary vectors would
force their sum to be zero, leaving the fourth vector zero.

After a linear change of coordinates, the four directions are
therefore
\[
e_1,\quad e_2,\quad e_3,\quad e_1+e_2+e_3.
\]

Translate the partition so that the line of direction
$e_1+e_2+e_3$ is
\[
\{000,111\}.
\]

The remaining six points must be paired by lines of directions
$e_1,e_2,e_3$, each occurring once.

The subgraph of the ordinary three-dimensional cube induced on
these six points is a cycle of length six. It has exactly two
perfect matchings, and each uses all three coordinate directions.

The two matchings are interchanged by translation by $111$,
which preserves the line $\{000,111\}$ as a set.

Hence the partition is unique up to affine equivalence.
\end{proof}

\begin{theorem}[Irreducible extremal building blocks]
\label{th:building-blocks}
Up to affine equivalence, the nontrivial A-primitive irreducible
extremal affine partitions over $\F_q$ are precisely:
\begin{enumerate}[label=\rm(\roman*)]
\item the partition of $\F_q$ into $q$ points;
\item when $q=2$, the partition $\Gtype$ of $\F_2^3$ into four
affine lines of distinct directions.
\end{enumerate}
\end{theorem}

\begin{proof}
Theorem~\ref{th:irreducible-restriction} leaves only codimension
one and, in the binary case, codimension two.

An extremal A-primitive partition of codimension one has ambient
dimension $r_1=1$ and is the partition into points.

The binary codimension-two case is Lemma~\ref{lem:G-unique}.
Both listed partitions are irreducible and extremal.
\end{proof}

\section{Canonical decomposition and classification}
\label{sec:classification}

\subsection{Recursive construction of all equality cases}

\begin{theorem}\label{th:recursive}
Every A-primitive extremal affine partition is obtained by a
finite sequence of independent-coordinate substitutions of the
building blocks in Theorem~\ref{th:building-blocks}, starting from
the trivial partition of the zero-dimensional space.

Conversely, every partition so obtained is A-primitive and
extremal.
\end{theorem}

\begin{proof}
We use induction on the number of parts.

The trivial partition is the base case. If the partition is
nontrivial and irreducible, the assertion is
Theorem~\ref{th:building-blocks}.

Otherwise, choose a nontrivial affine block. By
Lemma~\ref{lem:block}, the partition is an independent-coordinate
substitution of two A-primitive extremal partitions, each having
fewer parts.

By induction, both are obtained from the listed building blocks.
Their substitution gives the required representation of the
original partition.

The converse follows from Proposition~\ref{prop:substitution}.
\end{proof}

\subsection{Canonical root blocks}

An arbitrary sequence of substitutions can be written in the
simultaneous form \eqref{eq:simultaneous}, by grouping together the
coordinate spaces introduced below each child of the first
nontrivial root partition.

We show that the root blocks of such a representation are
intrinsic.

\begin{lemma}[Canonical root decomposition]\label{lem:canonical}
Let $\RR=\{A_1,\ldots,A_k\}$ be a nontrivial irreducible partition
of $W$, and let $\PP$ be obtained by independent-coordinate
substitution of partitions $\PP_i$ of $V_i$ into the respective
parts $A_i$.

Put
\[
V=W\oplus\bigoplus_{i=1}^kV_i,
\qquad
B_i=A_i\times\prod_{j=1}^kV_j.
\]

Every proper affine block of $\PP$ is contained in a single $B_i$.
Consequently, the $B_i$ are precisely the maximal proper affine
blocks of $\PP$.
\end{lemma}

\begin{proof}
Let $D$ be an affine block of $\PP$, and suppose that it contains
parts belonging to at least two different root blocks.

Let $\pi:V\to W$ denote the natural projection. Each part of
$\PP$ belonging to the root block $B_i$ projects onto the entire
affine subspace $A_i$. Hence
\[
\pi(D)=\bigcup_{i\in I}A_i
\]
for some $I$ with $|I|\ge2$.

The image $\pi(D)$ is affine. By irreducibility of $\RR$, this
implies
\[
I=\{1,\ldots,k\},
\qquad \pi(D)=W.
\]

For every $j$, the block $D$ contains a part belonging to some
root block $B_i$ with $i\ne j$. Such a part is unrestricted in
the $V_j$-coordinates. Therefore
\[
V_j\subseteq\dir(D).
\]

It follows that
\[
\bigoplus_{j=1}^kV_j\subseteq\dir(D).
\]
Together with $\pi(D)=W$, this gives $D=V$.

Thus every proper affine block lies in a single root block.
Since each $B_i$ is itself a proper affine block, the maximal
proper affine blocks are exactly the $B_i$.
\end{proof}

\begin{corollary}\label{cor:canonical}
The hierarchy of irreducible root partitions of an extremal
partition is intrinsic.

More precisely, the maximal proper affine blocks determine the
coarser root partition, and the primitive quotients of their
internal partitions determine the child partitions recursively.
\end{corollary}

\begin{proof}
Apply Lemma~\ref{lem:canonical} to the representation supplied by
Theorem~\ref{th:recursive}. The maximal proper affine blocks are
defined intrinsically and are preserved by affine isomorphisms.

Taking the primitive quotient of the partition formed by these
blocks recovers the root partition. Taking the primitive quotient
of the internal partition of each block recovers its child
partition.

The statement follows by recursion.
\end{proof}

\begin{proposition}[Affine-equivalence criterion]
\label{prop:equivalence}
Two A-primitive extremal partitions with irreducible root
decompositions are affinely equivalent if and only if there is an
affine equivalence of their primitive root partitions matching
root parts whose corresponding A-primitive child partitions are
affinely equivalent.
\end{proposition}

\begin{proof}
Necessity follows from Corollary~\ref{cor:canonical}.

For sufficiency, use the simultaneous direct-sum representations
of both partitions. Combine the given affine map on the root
space with affine maps between the matched child coordinate
spaces, permuting the summands according to the induced
correspondence between root parts.

The resulting affine isomorphism maps the parts of the first
partition onto the parts of the second.
\end{proof}

\begin{proof}[Proof of Theorem~\ref{th:main-classification}]
The constructive classification and its converse are
Theorem~\ref{th:recursive}. The canonical decomposition follows
from Corollary~\ref{cor:canonical} and
Proposition~\ref{prop:equivalence}.

For nonprimitive partitions, the same assertions apply to their
primitive quotients.
\end{proof}

\subsection{The case $q\ge3$}

\begin{corollary}\label{cor:qary-fractal}
Let $q\ge3$. Every A-primitive extremal affine partition is
affinely equivalent to a generalized fractal partition.
\end{corollary}

\begin{proof}
By Theorem~\ref{th:building-blocks}, the only nontrivial
irreducible building block is the partition of $\F_q$ into its
$q$ points.

Repeated independent-coordinate substitution of this partition
is exactly the generalized fractal construction.
\end{proof}

Thus arbitrary extremal partitions for $q\ge3$ are represented by
full rooted $q$-ary trees with independent coordinates.

The codimension of each part is the depth of its leaf.

An affine equivalence of the one-dimensional root partition
induces a permutation of its children of the form
\[
c\longmapsto ac+b,
\qquad a\in\F_q^\times,\quad b\in\F_q.
\]

Consequently, in the unequal-dimensional case the field labelling
of the children is understood modulo the natural action of
$\AGL(1,q)$ at each internal vertex. In general this group need not
be the entire symmetric group on the $q$ children.

\begin{corollary}[Homogeneous uniqueness for $q\ge3$]
\label{cor:qary-unique}
Let $q\ge3$. Every A-primitive partition of $\F_q^{r_m}$ into
$q^m$ affine subspaces of codimension $m$ is affinely equivalent
to the fractal partition.
\end{corollary}

\begin{proof}
The partition is extremal by
Corollary~\ref{cor:exact-dimension}. By
Corollary~\ref{cor:qary-fractal}, it is generalized fractal.

All its leaves have depth $m$. A full rooted $q$-ary tree in
which every leaf has depth $m$ is the complete $q$-ary tree of
depth $m$.

All children of any internal vertex have identical remaining
subtrees. Thus the edge labellings do not create distinct affine
equivalence classes in this homogeneous case.
\end{proof}

\subsection{The binary case}

For $q=2$, the two irreducible building blocks give two types of
internal vertices.

\begin{center}
\begin{tabular}{cccc}
\toprule
Type & Children & Independent coordinates & Codimension increment\\
\midrule
$\Btype$ & $2$ & $1$ & $1$\\
$\Gtype$ & $4$ & $3$ & $2$\\
\bottomrule
\end{tabular}
\end{center}

At a vertex of type $\Btype$, one uses the elementary binary
split. At a vertex of type $\Gtype$, one uses the partition
\eqref{eq:G} in a new three-dimensional coordinate space.

All coordinate spaces associated with distinct internal vertices
are independent.

If a tree has $b$ vertices of type $\Btype$ and $g$ vertices of
type $\Gtype$, then the associated partition has
\[
n=b+3g,\qquad s=1+b+3g=n+1.
\]

The codimension of a leaf equals its weighted depth, assigning
weight one to a vertex of type $\Btype$ and weight two to a vertex
of type $\Gtype$.

To describe affine equivalence of these trees, we record the
permutation action of the exceptional root.

\begin{lemma}\label{lem:G-action}
The affine automorphism group of the partition $\Gtype$ induces
the full symmetric group on its four parts.
\end{lemma}

\begin{proof}
There are seven possible sets of four distinct directions
occurring in such a partition.

Indeed, every such set consists of a basis of $\F_2^3$ and the
sum of its three vectors. Every ordered selection of three of
the four vectors is a basis. Thus the number of direction sets is
\[
\frac{|\GL(3,2)|}{4!}=\frac{168}{24}=7.
\]

For a fixed direction set, choose a line of one specified
direction in four ways. By the six-cycle argument in
Lemma~\ref{lem:G-unique}, there are exactly two compatible
matchings of the six remaining points.

Hence the total number of partitions of type $\Gtype$ in
$\F_2^3$ is
\begin{equation}\label{eq:G-number}
7\cdot4\cdot2=56.
\end{equation}

By Lemma~\ref{lem:G-unique}, these partitions form a single orbit
under $\AGL(3,2)$. The stabilizer of a fixed partition has order
\[
\frac{|\AGL(3,2)|}{56}
=
\frac{8\cdot168}{56}
=24.
\]

Its action on the four parts is faithful. Indeed, an affine
automorphism fixing every part setwise fixes all four direction
vectors. Three of these vectors form a basis, so the linear part
is the identity.

The remaining translation vector belongs to all four part
directions and must therefore be zero.

Thus the induced permutation group is a subgroup of $S_4$ of
order $24$, and hence equals $S_4$.
\end{proof}

The elementary binary root similarly induces the full symmetric
group on its two parts.

\begin{theorem}[Binary tree classification]
\label{th:binary-trees}
Affine-equivalence classes of A-primitive extremal binary affine
partitions are in bijection with isomorphism classes of finite
rooted unordered trees whose internal vertices have one of the
following types:
\begin{enumerate}[label=\rm(\roman*)]
\item a vertex of type $\Btype$ with two children;
\item a vertex of type $\Gtype$ with four children.
\end{enumerate}

The homogeneous partitions of codimension $m$ correspond precisely
to the trees whose leaves all have weighted depth $m$.
\end{theorem}

\begin{proof}
Existence of such a representation follows from
Theorem~\ref{th:recursive}.

Its hierarchy is intrinsic by Corollary~\ref{cor:canonical}.
The two root types are distinguished by their numbers of children
and their primitive dimensions.

By Lemma~\ref{lem:G-action} and the corresponding elementary fact
for $\Btype$, every permutation of the children is induced by an
affine automorphism of the A-primitive root partition.

Proposition~\ref{prop:equivalence} therefore identifies affine
equivalence precisely with isomorphism of the unordered rooted
trees preserving the two vertex types.

The weighted-depth assertion follows from additivity of
codimension under substitution.
\end{proof}

\subsection{The number of binary affine-equivalence classes}

Let $a_m$ be the number of affine-equivalence classes of
A-primitive extremal binary homogeneous partitions of
codimension $m$, with $a_0=1$ corresponding to the trivial
partition.

\begin{corollary}\label{cor:class-recurrence}
The numbers $a_m$ satisfy
\[
a_0=a_1=1,
\qquad
\boxed{
a_m=
\binom{a_{m-1}+1}{2}
+
\binom{a_{m-2}+3}{4}
\quad(m\ge2).
}
\]
\end{corollary}

\begin{proof}
A root of type $\Btype$ has an unordered pair of child trees of
weighted depth $m-1$. The number of such multisets is
$\binom{a_{m-1}+1}{2}$.

A root of type $\Gtype$ has an unordered multiset of four child
trees of weighted depth $m-2$. The number of these is
$\binom{a_{m-2}+3}{4}$.

The two root types are distinct, and
Theorem~\ref{th:binary-trees} ensures that no further
identifications are required.
\end{proof}

In particular,
\[
a_0=1,\quad a_1=1,\quad a_2=2,\quad a_3=4,\quad
a_4=15,\quad a_5=155.
\]

For $m=2$, the two types are the ordinary fractal partition
$\Ftype$ and the exceptional partition $\Gtype$.

For $m=3$, there are precisely four affine-equivalence classes:
\begin{equation}\label{eq:four-classes}
\begin{array}{ccl}
\mathrm{I}&:&(\Btype;\Ftype,\Ftype),\\
\mathrm{II}&:&(\Btype;\Ftype,\Gtype),\\
\mathrm{III}&:&(\Btype;\Gtype,\Gtype),\\
\mathrm{IV}&:&(\Gtype;\Btype,\Btype,\Btype,\Btype).
\end{array}
\end{equation}

Only Class~I is the ordinary binary fractal partition.

\begin{proof}[Proof of Theorem~\ref{th:main-homogeneous}]
The maximum dimension follows from
Corollary~\ref{cor:exact-dimension}.

The nonbinary uniqueness assertion is
Corollary~\ref{cor:qary-unique}.

The binary classification and the four codimension-three classes
follow from Theorem~\ref{th:binary-trees} and
Corollary~\ref{cor:class-recurrence}.
\end{proof}

\section{Asymptotic enumeration}
\label{sec:enumeration}

\subsection{Reduction to extremal A-primitive partitions}

Write
\[
g_q(h)=|\GL(h,q)|
=\prod_{j=0}^{h-1}(q^h-q^j),
\qquad g_q(0)=1.
\]
Equivalently,
\[
g_q(h)=q^{h^2}\prod_{j=1}^h(1-q^{-j}).
\]

For $0\le h\le n$, the Gaussian binomial coefficient is
\[
\Gauss{n}{h}
=
\frac{\prod_{j=0}^{h-1}(q^n-q^j)}
     {g_q(h)}.
\]

We first recall Tarannikov's decomposition
\eqref{eq:tar-decomposition}, giving its short proof for
completeness.

\begin{proposition}[Primitive-quotient decomposition]
\label{prop:count-decomposition}
For $n\ge m$,
\[
c_q(n,m)=
\sum_{h=m}^{r_m}
\Gauss{n}{h}c_q^*(h,m).
\]
\end{proposition}

\begin{proof}
Every partition counted by $c_q(n,m)$ has a unique common
direction $D$.

If its essential dimension is $h$, then
\[
\dim D=n-h.
\]
There are $\Gauss{n}{h}$ choices for $D$.

The primitive quotient is a partition of the $h$-dimensional
space $\F_q^n/D$ into $q^m$ affine subspaces of codimension $m$.
For each fixed $D$, the number of such primitive quotients is
$c_q^*(h,m)$.

Conversely, the inverse image under the quotient map of every
such A-primitive partition has common direction exactly $D$.

The possible values of $h$ satisfy
\[
m\le h\le r_m
\]
by Theorem~\ref{th:main-bound}. Summing over them proves the
formula.
\end{proof}

For fixed $q$ and $h$,
\begin{equation}\label{eq:gauss-asymptotic}
\Gauss{n}{h}
=
\frac{q^{hn}}{g_q(h)}
\prod_{j=0}^{h-1}(1-q^{j-n})
=
\frac{q^{hn}}{g_q(h)}
+O\left(q^{(h-1)n}\right).
\end{equation}

Consequently,
\begin{equation}\label{eq:general-asymptotic}
c_q(n,m)=
C_q(m)q^{r_mn}
+O\left(q^{(r_m-1)n}\right),
\end{equation}
where
\begin{equation}\label{eq:C-normalization}
\boxed{
C_q(m)=\frac{c_q^*(r_m,m)}{g_q(r_m)}.
}
\end{equation}

Equivalently, in terms of the $q$-Pochhammer symbol,
\[
C_q(m)=
\frac{c_q^*(r_m,m)}
{q^{r_m^2}(1/q;1/q)_{r_m}},
\qquad
(1/q;1/q)_h=\prod_{j=1}^h(1-q^{-j}).
\]

For convenience, we set
\[
c_q^*(0,0)=1,\qquad C_q(0)=1.
\]

\begin{remark}
For fixed $q$ and $m$, Proposition~\ref{prop:count-decomposition}
also shows that $c_q(n,m)$ is a polynomial in $q^n$ of degree
exactly $r_m$.

Indeed,
\[
\Gauss{n}{h}
=
\frac1{g_q(h)}
\prod_{j=0}^{h-1}(q^n-q^j).
\]
Thus $C_q(m)$ is precisely the leading coefficient of this
polynomial.
\end{remark}

\subsection{Counting independent-coordinate substitutions}

The following counting lemma allows us to enumerate partitions
with a prescribed irreducible root type without counting different
coordinate representations of the same partition more than once.

\begin{lemma}[Normalized substitution count]
\label{lem:count-substitution}
Let a family of A-primitive irreducible root partitions of
$\F_q^d$ consist of $u$ distinct unordered partitions, each with
$k$ parts of codimension $a$.

Let a family of A-primitive child partitions of $\F_q^h$
consist of $v$ distinct unordered partitions, all of the same
codimension $b$.

Assume that both families are closed under affine isomorphisms of
their ambient spaces.

Put
\[
N=d+kh.
\]

Let $w$ be the number of distinct unordered partitions of
$\F_q^N$ obtained by independent-coordinate substitution of a
child partition from the prescribed family into each part of a
root partition from the prescribed family, allowing arbitrary
affine changes of ambient coordinates.

Then
\begin{equation}\label{eq:normalized-substitution}
\boxed{
\frac{w}{g_q(N)}
=
\frac{u}{g_q(d)}
q^{-akh}
\left(\frac{v}{g_q(h)}\right)^k.
}
\end{equation}
\end{lemma}

\begin{proof}
Write $V=\F_q^N$.

By Lemma~\ref{lem:canonical}, the maximal proper affine blocks
recover the root partition intrinsically. In particular, their
common direction is uniquely determined by the final partition.

\medskip
\noindent
\emph{Step 1: Choosing the root quotient.}

Let $K$ be the common direction of the root blocks.
It has dimension $kh$.

There are
\[
\Gauss{N}{d}
\]
choices for $K$. For each choice, the quotient $V/K$ has dimension
$d$, and there are $u$ choices for its A-primitive root partition.

Let $B_1,\ldots,B_k$ denote the inverse images of its parts, and
put
\[
U_i=\dir(B_i).
\]
Then
\[
K\subseteq U_i,
\qquad
\dim U_i=N-a,
\qquad
\dim(U_i/K)=d-a.
\]

\medskip
\noindent
\emph{Step 2: Choosing the essential child spaces on $K$.}

For each $i$, the internal partition of $B_i$ has essential
dimension $h$.

Let $D_i$ be its common direction, considered as a subspace of
$U_i$, and let
\[
X_i=D_i^\perp\subseteq U_i^*
\]
be its essential dual space.

In an independent-coordinate representation, restriction to $K$
maps $X_i$ isomorphically onto an $h$-dimensional subspace
$W_i\subseteq K^*$, and these subspaces satisfy
\begin{equation}\label{eq:dual-child-sum}
K^*=W_1\oplus\cdots\oplus W_k.
\end{equation}

The number of decompositions \eqref{eq:dual-child-sum}, assigning
one summand to each specified root block, is
\[
\frac{g_q(kh)}{g_q(h)^k}.
\]

There is no division by $k!$: the root blocks have already been
chosen as actual affine subsets of $V$, and the summands are
assigned to these blocks.

\medskip
\noindent
\emph{Step 3: Extending the child spaces.}

For each $i$, the restriction map
\[
\rho_i:U_i^*\longrightarrow K^*
\]
is surjective and has kernel of dimension $d-a$.

For a fixed $W_i$, the number of $h$-dimensional subspaces
$X_i\subseteq U_i^*$ such that
\[
\rho_i|_{X_i}:X_i\longrightarrow W_i
\]
is an isomorphism equals
\[
q^{h(d-a)}.
\]

Indeed, after choosing one linear section over $W_i$, all other
such subspaces are graphs of linear maps from $W_i$ to
$\ker\rho_i$.

These choices can be made independently for all $k$ root blocks.

Each $X_i$ determines its annihilator $D_i$ inside $U_i$.
The affine quotient $B_i/D_i$ has dimension $h$.
There are exactly $v$ choices for the child partition of this
quotient.

\medskip
\noindent
\emph{Step 4: Verification of the direct-sum condition.}

We verify that every choice made above yields an
independent-coordinate substitution, rather than a more general
affine refinement.

By \eqref{eq:dual-child-sum}, there is a decomposition
\[
K=K_1\oplus\cdots\oplus K_k,
\qquad \dim K_i=h,
\]
such that $W_i$ annihilates every $K_j$, $j\ne i$, and pairs
nondegenerately with $K_i$.

Choose a linear section
\[
\sigma:V/K\longrightarrow V
\]
of the quotient map, and put
\[
A_i=U_i/K\subseteq V/K.
\]

For each $i$ and each $y\in A_i$, there is a unique $z_i(y)\in K_i$
such that
\[
x(\sigma(y)+z_i(y))=0
\qquad\text{for all }x\in X_i.
\]
Existence and uniqueness follow from the nondegenerate pairing of
$X_i$ with $K_i$.

The map $z_i:A_i\to K_i$ is affine.
Extend it to a linear map
\[
\widetilde z_i:V/K\to K_i.
\]

Define another section by
\[
\sigma'(y)=\sigma(y)+\sum_{i=1}^k\widetilde z_i(y).
\]

Since every $X_i$ annihilates $K_j$ for $j\ne i$, we have
\[
\sigma'(A_i)\subseteq D_i
\]
for every $i$.

Moreover,
\[
D_i=
\sigma'(A_i)\oplus\bigoplus_{j\ne i}K_j,
\]
as follows from the inclusions and equality of dimensions.

Thus, in the ambient decomposition
\[
V=\sigma'(V/K)\oplus K_1\oplus\cdots\oplus K_k,
\]
the internal partition of $B_i$ restricts only the coordinates of
$K_i$, in addition to the root conditions defining $B_i$.
Any affine offsets in the $K_i$-coordinates are already included
in the choice of the child partition.

This is exactly the required independent-coordinate
representation.

Conversely, the canonical root decomposition, the common
directions $D_i$, and the resulting quotient partitions are all
intrinsic. Hence the construction does not overcount.

\medskip
\noindent
\emph{Step 5: Multiplication of the factors.}

The total number is
\[
w=
\Gauss{N}{d}u
\frac{g_q(kh)}{g_q(h)^k}
q^{kh(d-a)}v^k.
\]

Using
\[
\Gauss{N}{d}
=
\frac{g_q(N)}
{g_q(d)g_q(kh)q^{dkh}},
\]
we obtain
\[
\frac{w}{g_q(N)}
=
\frac{u}{g_q(d)}
q^{-akh}
\left(\frac{v}{g_q(h)}\right)^k.
\]
\end{proof}

\begin{remark}
The factor $q^{kh(d-a)}$ in the proof is necessary.
An essential child space is first prescribed only by its
restriction to the common root direction $K$. It may have
different extensions along the direction of the corresponding
root part in $V/K$.

For the elementary point partition one has $d=a=1$, so this
extension factor is one. For the exceptional binary root,
$d=3$ and $a=2$, and the factor is nontrivial.
\end{remark}

\subsection{The nonbinary case}

Suppose $q\ge3$.

Every extremal homogeneous partition of codimension $m\ge1$ has
the elementary point partition as its irreducible root.

The root parameters in Lemma~\ref{lem:count-substitution} are
\[
d=a=1,\qquad k=q,\qquad u=1.
\]

Each child is an extremal homogeneous partition of codimension
$m-1$ and dimension
\[
h=r_{m-1}.
\]

Since $g_q(1)=q-1$, the normalized counting formula gives
\begin{equation}\label{eq:Cq-recurrence}
C_q(m)
=
\frac1{q-1}
q^{-qr_{m-1}}C_q(m-1)^q,
\qquad C_q(0)=1.
\end{equation}

\begin{proposition}\label{prop:nonbinary-count}
For $q\ge3$,
\[
C_q(m)
=
\frac1{(q-1)^{r_m}q^{A_q(m)}}.
\]
Equivalently,
\begin{equation}\label{eq:primitive-q-count}
\boxed{
c_q^*(r_m,m)
=
\frac{g_q(r_m)}
{(q-1)^{r_m}q^{A_q(m)}}.
}
\end{equation}
\end{proposition}

\begin{proof}
We use induction on $m$ in \eqref{eq:Cq-recurrence}.

The identities
\[
r_m=1+qr_{m-1}
\]
and
\[
A_q(m)=qA_q(m-1)+qr_{m-1}
\]
give
\begin{align*}
C_q(m)
&=\frac1{q-1}q^{-qr_{m-1}}
\left(
(q-1)^{-r_{m-1}}q^{-A_q(m-1)}
\right)^q\\
&=(q-1)^{-r_m}q^{-A_q(m)}.
\end{align*}

The primitive count follows from \eqref{eq:C-normalization}.
\end{proof}

The factor in \eqref{eq:primitive-q-count} also has a direct
interpretation in terms of the complete $q$-ary tree.

At an internal vertex of depth $j$, the splitting functional may
be multiplied by a nonzero scalar and modified by an arbitrary
linear combination of the $j$ ancestor functionals.

On the corresponding affine block, the ancestor functionals are
constant. Thus such a modification changes only the labelling of
the children by an affine permutation of $\F_q$.

There are $(q-1)q^j$ possible choices at that vertex.
The intrinsic tree decomposition shows that these are precisely
the ambiguities in recovering a coordinate basis from the
partition.

Since the complete tree has $q^j$ internal vertices at depth $j$,
the resulting factor is
\[
\prod_{j=0}^{m-1}\bigl((q-1)q^j\bigr)^{q^j}
=
(q-1)^{r_m}q^{A_q(m)},
\]
in agreement with \eqref{eq:primitive-q-count}.

For example,
\[
C_q(1)=\frac1{q-1},
\]
\[
C_q(2)=\frac{q^{-q}}{(q-1)^{q+1}},
\]
and
\[
C_q(3)=
\frac{q^{-q-2q^2}}{(q-1)^{q^2+q+1}}.
\]

\subsection{The binary recurrence}

Suppose now that $q=2$, and write
\[
r_m=2^m-1,\qquad C_m=C_2(m).
\]

By Theorem~\ref{th:binary-trees}, every nontrivial extremal
binary partition has one of two possible irreducible root types.

For a root of type $\Btype$, the parameters of
Lemma~\ref{lem:count-substitution} are
\[
d=a=1,\qquad k=2,\qquad u=1.
\]
Each child has codimension $m-1$ and essential dimension
$r_{m-1}$. Its normalized contribution is
\begin{equation}\label{eq:B-contribution}
C_m^{(\Btype)}
=
2^{-2r_{m-1}}C_{m-1}^2.
\end{equation}

For a root of type $\Gtype$, the parameters are
\[
d=3,\qquad a=2,\qquad k=4,\qquad u=56.
\]
By \eqref{eq:G-number},
\[
\frac{u}{g_2(3)}
=
\frac{56}{168}
=
\frac13.
\]
Each child has codimension $m-2$ and essential dimension
$r_{m-2}$. The normalized contribution is
\begin{equation}\label{eq:G-contribution}
C_m^{(\Gtype)}
=
\frac13\,2^{-8r_{m-2}}C_{m-2}^4.
\end{equation}

The two root types are intrinsically distinct. Adding their
contributions gives the following recurrence.

\begin{proposition}\label{prop:binary-count}
The binary leading constants satisfy
\[
C_0=C_1=1
\]
and, for $m\ge2$,
\begin{equation}\label{eq:C2-recurrence}
\boxed{
C_m=
2^{-2(2^{m-1}-1)}C_{m-1}^2
+
\frac13\,2^{-8(2^{m-2}-1)}C_{m-2}^4.
}
\end{equation}
\end{proposition}

It is convenient to normalize by the contribution of the
ordinary binary fractal partition.

Put
\[
A_m=A_2(m)=\sum_{j=0}^{m-1}j2^j
=(m-2)2^m+2,
\]
and define
\[
D_m=2^{A_m}C_m.
\]

The identities
\[
A_m=2A_{m-1}+2r_{m-1}
\]
and
\[
A_m-4A_{m-2}-8r_{m-2}=2
\]
transform \eqref{eq:C2-recurrence} into
\begin{equation}\label{eq:D-recurrence}
\boxed{
D_0=D_1=1,\qquad
D_m=D_{m-1}^2+\frac43D_{m-2}^4
\quad(m\ge2).
}
\end{equation}

\begin{proof}[Proof of Theorem~\ref{th:main-enumeration}]
The general asymptotic expansion is
\eqref{eq:general-asymptotic}.

For $q\ge3$, the leading constant is given by
Proposition~\ref{prop:nonbinary-count}.

For $q=2$, it follows from
Proposition~\ref{prop:binary-count} and the normalization
\eqref{eq:D-recurrence}.
\end{proof}

\subsection{Explicit binary values}

For $m=2$, formula \eqref{eq:C2-recurrence} yields
\[
C_2(2)=\frac14+\frac13=\frac7{12}.
\]

The two terms correspond respectively to the ordinary fractal
partition and to the exceptional irreducible partition.

Since $g_2(3)=168$, the numbers of A-primitive partitions of these
two types in $\F_2^3$ are
\[
\frac{168}{4}=42,
\qquad
\frac{168}{3}=56.
\]

In particular,
\[
c_2^*(3,2)=98.
\]

For $h=2$, there is only one A-primitive codimension-two partition
of $\F_2^2$, namely its partition into points.
Thus Proposition~\ref{prop:count-decomposition} gives
\[
c_2(n,2)=\Gauss{n}{2}+98\Gauss{n}{3},
\]
where the Gaussian coefficients in this formula are evaluated at
$q=2$.

Simplification yields
\[
c_2(n,2)=
\frac13(2^n-1)(2^{n-1}-1)(7\cdot2^{n-1}-13),
\]
recovering \eqref{eq:agievich}.

For $m=3$, we obtain
\begin{align*}
C_2(3)
&=
2^{-6}\left(\frac7{12}\right)^2
+
\frac13\,2^{-8}\\
&=
\frac{49}{9216}+\frac{12}{9216}\\
&=\boxed{\frac{61}{9216}}.
\end{align*}

Consequently,
\begin{equation}\label{eq:binary-m3-asymptotic}
\boxed{
c_2(n,3)\sim\frac{61}{9216}\,2^{7n}.
}
\end{equation}

The individual contributions of the four affine-equivalence
classes in \eqref{eq:four-classes} are given in
Table~\ref{tab:binary-m3}.

\begin{table}[ht]
\centering
\renewcommand{\arraystretch}{1.9}
\begin{tabular}{clc}
\toprule
Class & Root and child types &
Normalized contribution\\
\midrule
I &
$(\Btype;\Ftype,\Ftype)$ &
$\displaystyle\frac1{1024}$\\
II &
$(\Btype;\Ftype,\Gtype)$ &
$\displaystyle\frac1{384}$\\
III &
$(\Btype;\Gtype,\Gtype)$ &
$\displaystyle\frac1{576}$\\
IV &
$(\Gtype;\Btype,\Btype,\Btype,\Btype)$ &
$\displaystyle\frac1{768}$\\
\midrule
& Total & $\displaystyle\frac{61}{9216}$\\
\bottomrule
\end{tabular}
\caption{Normalized numbers of extremal binary partitions of
codimension three. Each contribution is the number of partitions
of the indicated type in $\F_2^7$ divided by $|\GL(7,2)|$.}
\label{tab:binary-m3}
\end{table}

Indeed, the three terms with root $\Btype$ are obtained by
expanding
\[
2^{-6}\left(\frac14+\frac13\right)^2,
\]
where the mixed term includes both assignments of the two distinct
child types to the two specified root parts.

The fourth term is the contribution of the exceptional root.

Since
\[
g_2(7)=
127\cdot126\cdot124\cdot120\cdot112\cdot96\cdot64
=
163\,849\,992\,929\,280
\]
and
\[
\frac{g_2(7)}{9216}=17\,778\,862\,080,
\]
we obtain the exact extremal count
\begin{equation}\label{eq:binary-m3-exact}
\boxed{
c_2^*(7,3)=
61\cdot17\,778\,862\,080
=
1\,084\,510\,586\,880.
}
\end{equation}

Of these partitions,
\[
871\,164\,241\,920
\]
have an elementary binary root, and
\[
213\,346\,344\,960
\]
have an exceptional four-line root.

Their sum agrees with \eqref{eq:binary-m3-exact}.

For the next codimension, the normalized recurrence gives
\[
D_2=\frac73,\qquad
D_3=\frac{61}{9},
\]
and
\[
D_4=
\left(\frac{61}{9}\right)^2+
\frac43\left(\frac73\right)^4
=
\frac{20767}{243}.
\]
Since $A_2(4)=34$, it follows that
\[
C_2(4)=\frac{20767}{243\cdot2^{34}}.
\]

\section{Concluding remarks}

The essential-dimension inequality
\[
(q-1)d(\PP)\le|\PP|-1
\]
holds for arbitrary affine partitions, including those whose
parts have different dimensions.

Its proof uses the successive extraction of affine fibres with
decreasing common directions. This makes the sets of indices
encountered in different extractions disjoint and permits the
application of strong induction on the number of parts.

The equality conditions have two principal consequences.
First, unions of parts contained in a fixed layer of an occupied
linear functional are themselves affine subspaces.
Second, every nontrivial affine block decomposes an extremal
partition into two extremal primitive quotients on independent
coordinate spaces.

These properties reduce the classification to irreducible
homogeneous partitions. The dual rank inequality then excludes
all nontrivial irreducible possibilities except the elementary
point partition and, over $\F_2$, the exceptional four-line
partition.

Thus the distinction between binary and nonbinary fields is
accounted for by a single additional irreducible building block.

For fixed codimension, the classification determines not only the
maximum essential dimension
\[
r_m=\frac{q^m-1}{q-1},
\]
but also the leading asymptotic constant in the enumeration of
all affine partitions, without any primitivity assumption.

In comparison, coordinate subcube partitions and arbitrary affine
partitions have the respective asymptotic orders
\[
c_q^{\mathrm{coord}}(n,m)\sim n^{r_m},
\qquad
c_q(n,m)\sim C_q(m)q^{r_mn}.
\]

The same extremal parameter $r_m$ appears in both formulas.
The difference in growth reflects the distinction between
choosing essential coordinate positions and choosing an arbitrary
essential linear quotient.

\vskip 3truemm

\noindent
{\bf Use of AI.}
The author developed the ideas arising from his articles \cite{Tar2022,Tar2024} 
in close collaboration with various models of GPT, Claude, 
Google, and DeepSeek. On the base of a long draft prepared before, 
the key approach (Lemma \ref{lem:invariant}) was found by GPT-6.3 Astra, 
which then carried out a restructuring of the text.

\end{document}